\documentclass{siamart251216}
\usepackage{graphicx}
\usepackage{mathtools}
\usepackage{amssymb}
\usepackage{algpseudocode}
\usepackage{booktabs}
\usepackage{multirow}
\usepackage{siunitx}
\usepackage{bm}
\usepackage{microtype}
\usepackage{xcolor}
\usepackage[normalem]{ulem}

\DeclareMathOperator*{\argmax}{arg\,max}
\DeclareMathOperator{\supp}{supp}
\DeclareMathOperator{\conv}{conv}
\DeclareMathOperator{\ext}{ext}
\DeclareMathOperator{\uext}{\underline{ext}}
\DeclareMathOperator{\proj}{proj}
\DeclarePairedDelimiter{\norm}{\lVert}{\rVert}
\DeclarePairedDelimiter{\abs}{\lvert}{\rvert}
\DeclarePairedDelimiterX{\ip}[2]{\langle}{\rangle}{#1, #2}

\newcommand{\bR}{\mathbb{R}}
\newcommand{\bP}{\mathbb{P}}
\newcommand{\cB}{\mathcal{B}}
\newcommand{\cC}{\mathcal{C}}
\newcommand{\cH}{\mathcal{H}}
\newcommand{\cI}{\mathcal{I}}
\newcommand{\cO}{\mathcal{O}}
\newcommand{\cP}{\mathcal{P}}
\newcommand{\cS}{\mathcal{S}}
\newcommand{\cW}{\mathcal{W}}
\newcommand{\tcI}{\tilde{\cI}}
\newcommand{\tm}{\tilde{m}}
\newcommand{\tn}{\tilde{n}}
\newcommand{\tOmega}{\tilde{\Omega}}
\newcommand{\hB}{\hat{B}}
\newcommand{\hi}{\hat{\imath}}
\newcommand{\hlambda}{\hat{\lambda}}
\newcommand{\hnu}{\hat{\nu}}
\newcommand{\hp}{\hat{p}}
\newcommand{\hy}{\hat{y}}
\newcommand{\us}{\underline{s}}
\newcommand{\os}{\overline{s}}
\newcommand{\ones}{\bm{1}}

\title{%
	A Geometric Algorithm for Free-Support\\ Wasserstein Barycenters of Discrete Measures%
	\thanks{%
		Submitted to the editors DATE.%
		\funding{%
			This work was supported by the Swedish Research Council (VR) under grant 2020-03454,
			KTH Digital Futures, and the Wallenberg AI, Autonomous Systems and Software Program
			(WASP) funded by the Knut and Alice Wallenberg Foundation.%
		}%
	}%
}

\author{%
	Alfred Wärnsäter%
	\thanks{%
		Department of Mathematics,
		KTH Royal Institute of Technology, Stockholm, Sweden
		(\email{alfwar@kth.se}, \email{johan79@kth.se}).%
	}%
	\and
	Axel Ringh%
	\thanks{%
		Department of Mathematical Sciences,
		Chalmers University of Technology
		and
		University of Gothenburg, Gothenburg, Sweden
		(\email{axelri@chalmers.se}).%
	}%
	\and
	Johan Karlsson%
	\footnotemark[2]%
}

\headers{%
	Geometric Algorithm for Free-Support Barycenters%
}{%
	Alfred Wärnsäter, Axel Ringh, and Johan Karlsson%
}

\begin{document}

\maketitle

\begin{abstract}
    We propose an iterative geometric algorithm for computing free-support~$2$-Wasserstein
	barycenters of discrete measures in Euclidean space to arbitrary precision.
	In each iteration, the algorithm constructs a candidate support for the barycenter
	and solves a barycenter problem on this restricted support.
    More specifically, the support is updated using the vertices of a Minkowski sum of convex
	polytopes, where each polytope carries the dual information associated with each measure.
    We show that this procedure preserves global feasibility of the dual potentials
	and reduces the duality gap by at least a factor of two.
	For rational input in fixed dimension, we obtain an exact polynomial-time algorithm.
	Additionally, we develop a practical implementation based on column generation in a
	multimarginal formulation of the problem,  combined with a spatial
	branch-and-bound routine  to obtain dual bounds efficiently.
	Numerical experiments show that the method computes highly accurate barycenters with
	competitive runtimes compared with existing solvers.    
\end{abstract}



\section{Introduction}
\begin{figure}[tb]
	\centering
	\includegraphics{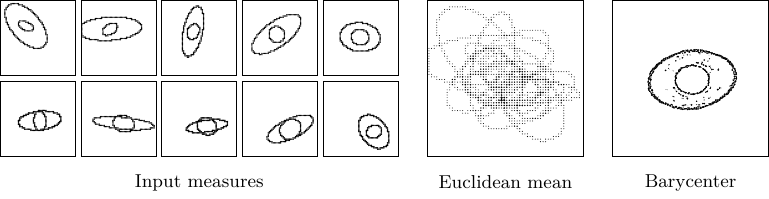}
	\caption{
		Ten input measures (left), their pointwise Euclidean mean (middle), and
		their~$2$-Wasserstein barycenter (right).
		Note how the barycenter captures the geometric features of the data.
	}
	\label{fig:mean_vs_wb}
\end{figure}

The Wasserstein barycenter was introduced and studied in~\cite{agueh2011barycenters} as a
generalization of displacement interpolation~\cite{villani2009optimal} to multiple probability
measures.
It can be seen as a Fréchet mean~\cite{frechet1948elements} in Wasserstein
space~\cite{panaretos2019statistical}, providing a natural way to average
distributions while respecting their underlying geometric features (illustrated
in~\cref{fig:mean_vs_wb}).
Despite its conceptual simplicity, the Wasserstein barycenter is a fundamental mathematical tool
that has had a substantial impact both on the theoretical understanding of the
geometry of distributions and on applications in areas
such as statistics, computer vision, and machine learning.
Examples of such applications include clustering~\cite{cuturi2014fast}, Bayesian
inference~\cite{srivastava2018scalable}, sensor fusion~\cite{elvander2020multimarginal}, image
interpolation~\cite{solomon2015convolutional}, and economic
matching~\cite{carlier2010matching, carlier2015numerical}.

Most computational approaches for discrete Wasserstein barycenter problems are either fixed-support
methods, where the support is prespecified, or free-support methods, where
finding the support is also a part of the algorithm.
Free-support methods often use linear programming (LP) and the geometry of the ambient space.
In particular, the free-support barycenter problem for discrete marginals can be formulated and
solved directly as an LP where the number of variables
is exponential in the number of marginals~\cite{anderes2016discrete, borgwardt2020improved}.
The free-support barycenter problem is in general NP-hard when both the spatial dimension and the
number of input measures may vary~\cite{altschuler2022wasserstein}, but is polynomial-time solvable
for rational input in fixed dimension~\cite{altschuler2021wasserstein}.
In this work we develop a new polynomial-time algorithm for the free-support
$2$-Wasserstein barycenter problem in Euclidean space, together with a practical implementation that 
substantially improves on the runtime compared to existing
high-precision methods and is viable for problems in higher dimensions.

\subsection{Our contributions}
Our proposed algorithm solves the barycenter problem on a sequence of restricted support sets.
We use the dual potentials to lift the input atoms in each marginal into a space with dimension one
higher than the original space.
In the lifted space, we form the Minkowski sum of their convex hulls and project its lower-hull
vertices back into the original space to obtain an improved support set.
The algorithm maintains a candidate barycenter, which gives an upper bound, and feasible dual
potentials, which give a lower bound on the optimal objective value.

Specifically, our main contributions are the following:
\begin{enumerate}
	\item We show that if the candidate set contains all projected lower-hull vertices for the
	current globally feasible dual potentials, then the midpoint of these potentials and any dual
	potentials feasible on that set is globally feasible.
	If the set also contains the support of the current barycenter, solving the restricted
	problem reduces the duality gap by at least half.
	\item For fixed spatial dimension, the number of vertices of the Minkowski sum is polynomial
	in the number of input atoms.
	Using sparse optimal solutions on the candidate sets and this bound, we prove that the
	algorithm computes an exact optimal barycenter in polynomial time for rational input in
	fixed dimension.
	\item We develop a practical algorithm that solves each restricted barycenter problem by
	column generation, and prove geometric gap reduction whenever the restricted problem
	is solved to a certain tolerance.
	We also develop a spatial branch-and-bound procedure that gives global dual bounds and
	additional candidate points without full vertex enumeration.
\end{enumerate}
Additionally, we provide numerical experiments that compare the implementation with existing methods
on two-dimensional and higher-dimensional instances.

\subsection{Related work}
The Wasserstein barycenter problem has been extensively studied.
The first polynomial-time algorithm for the free-support problem in fixed
dimension~\cite{altschuler2021wasserstein} combines the ellipsoid method with a geometric separation
oracle for the dual problem.
The oracle constructs a Laguerre--Voronoi diagram for each marginal and enumerates the cells of the
arrangement induced by the associated hyperplanes, which arise from pairwise comparisons of atoms
within each marginal.

Another line of work is based on column generation.
Here,  a multimarginal optimal transport LP is typically solved using only
a subset of the possible variables and new columns are generated from dual information.
GenCol~\cite{friesecke2022genetic, friesecke2023gencol} proposes columns by randomly modifying
positive-mass tuples and accepts those with negative reduced cost.
The Dantzig--Wolfe approach in~\cite{borgwardt2022column} instead uses optimal transport to solve
the pricing problem, but it must process a vector whose size can grow exponentially with the number
of input measures even in fixed dimension.
The method introduced in~\cite{borgwardt2024integer} uses a mixed-integer pricing problem and a
branch-and-bound procedure to avoid enumerating all reduced costs.

For the fixed-support problem, unregularized solvers include the Bregman alternating direction
method of multipliers (ADMM)~\cite{ye2017fast}, interior-point methods~\cite{ge2019interiorpoint},
symmetric Gauss--Seidel ADMM~\cite{yang2021fast}, and mirror-prox and dual-extrapolation
methods~\cite{dvinskikh2021improved}.
These solvers can be alternated with updates of the support locations, but these procedures can
converge to suboptimal configurations~\cite{cuturi2014fast, ye2017fast, ge2019interiorpoint}.

Entropic regularization enables efficient use of different types of Sinkhorn iterations on
fixed supports~\cite{benamou2015iterative, lin2020fixedsupport}, but introduces regularization bias
in addition to any error caused by restricting the support.
Sharp Sinkhorn approximations~\cite{luise2018differential} and Sinkhorn
divergences~\cite{janati2020debiased} address this bias in different ways.
Regularized methods that vary the support include Frank--Wolfe updates for Sinkhorn-divergence
barycenters~\cite{luise2019sinkhorn} and damped Sinkhorn iterations for doubly entropic
barycenters~\cite{vaskevicius2023computational}.

For the free-support, unregularized problem, finite-support approximation algorithms include a
sparse~$2$-approximation obtained from the union of the input supports~\cite{borgwardt2022lpbased}
and a polynomial-time approximation scheme using candidate points from small collections of input
atoms~\cite{wang2026closing}.
Other free-support algorithms make use of bimarginal transport solves and also have
approximation guarantees~\cite{lindheim2023simple}.
For continuous inputs, approaches include fixed-point and gradient methods for Gaussian or
location-scatter families~\cite{alvarez-esteban2016fixedpoint, chewi2020gradient}, stochastic
methods~\cite{claici2018stochastic}, and machine learning
methods~\cite{fan2021scalable, korotin2021continuous}.

\subsection{Organization of the paper}
\Cref{sec:prob_form,sec:geom} introduce the formulation and geometry of the
problem.
In~\cref{sec:prop_algo}, we use this geometry to show that the dual midpoint update
preserves global feasibility and that each iteration reduces the duality gap by at least half.
We then prove that the algorithm computes an exact barycenter in polynomial time for rational input
in fixed dimension.
\Cref{sec:practical_algo,sec:num_res} describe the practical algorithm and
numerical results, and~\cref{sec:conc_disc} concludes the paper.

\section{Problem formulation}
\label{sec:prob_form}
Let~$\bP(\bR^d)$ denote the Borel probability measures on~$\bR^d$ with finite second moments, and
write $[J] \coloneq \{ 1, \dots, J \}$.
Given measures~$\mu_j \in \bP(\bR^d)$, $j \in [J]$, let~$w \in \bR^J$ satisfy~$w_j > 0$
and~$\sum_{j=1}^J w_j = 1$.
A~$2$-Wasserstein barycenter~$\hnu$~\cite{agueh2011barycenters} is a minimizer of
\begin{equation} \label{eq:wb}
	\min_{\nu \in \bP(\bR^d)}
	\sum_{j=1}^{J} w_j \cW_2^2(\mu_j, \nu).
\end{equation}
Here~$\cW^2_2(\mu, \nu)$ is the squared~$2$-Wasserstein distance,
\[
	\cW^2_2(\mu, \nu)
	\coloneq
	\min_{\gamma \in \Pi(\mu, \nu)}
	\int_{\bR^d \times \bR^d} \norm{x - y}_2^2 \, d\gamma(x, y),
\]
where~$\Pi(\mu, \nu)$ denotes the set of couplings with marginals~$\mu$ and~$\nu$.

We assume from now on that the input measures are finitely supported:
\[
	\mu_j \coloneq \sum_{i_j=1}^{n_j} m_{j, i_j} \delta_{x_{j, i_j}},
\]
where~$\delta_x$ denotes the measure at~$x$ with unit mass.
For each~$j$, we assume that the atoms $x_{j, 1}, \dots, x_{j, n_j} \in \bR^d$ are distinct and that
their masses satisfy~$m_{j, i_j} > 0$ for~$i_j \in [n_j]$ and $\sum_{i_j=1}^{n_j} m_{j, i_j} = 1$.
We write $n_j \coloneq \abs{\supp \mu_j}$ for the cardinality of the support
and $m_j \coloneq (m_{j, 1}, \dots, m_{j, n_j})^\top$ for the vector of masses.

Let $\cI \coloneq [n_1] \times \dots \times [n_J]$ index the choices of one atom from each measure.
For each tuple~$i \in \cI$, the unique minimizer of $\sum_{j=1}^J w_j \norm{y - x_{j, i_j}}_2^2$
over~$y \in \bR^d$ is the weighted mean
\[
	\hy_i \coloneq \sum_{j=1}^{J} w_j x_{j, i_j}.
\]
We call~$\hy_i$ the \emph{center} of tuple~$i$ and write $\cS \coloneq \{ \hy_i \mid i \in \cI \}$.
Every optimal barycenter~$\hnu$ is discrete and satisfies~$\supp \hnu \subseteq \cS$.
Moreover, an optimal barycenter exists with~$\abs{\supp \hnu} \le r$, where~$r \coloneq N - J + 1$
and~$N \coloneq \sum_{j=1}^J n_j$~\cite{anderes2016discrete, lindheim2023simple}.

Write $B(\nu) \coloneq \sum_{j=1}^{J} w_j \cW_2^2(\mu_j, \nu)$ for the objective in~\cref{eq:wb}
and~$\hB \coloneq B(\hnu)$ for its optimal value.
For a nonempty finite set~$\Omega \subseteq \bR^d$, the barycenter problem restricted to~$\Omega$ is
\begin{equation} \label{eq:wb_restr}
	\min_{\nu \in \bP(\bR^d)}
	\bigl\{
		B(\nu)
		\bigm|
		\supp \nu \subseteq \Omega
	\bigr\}.
\end{equation}
Note that the measure may assign zero mass to points of~$\Omega$, and that
taking~$\Omega = \cS$ gives a problem equivalent to the unrestricted barycenter
problem~\cref{eq:wb}.

Note that~$\cS$ may contain up to~$\prod_{j=1}^J n_j$ distinct points, which means that solving
over the entire candidate support directly can be expensive.
Our algorithm solves~\cref{eq:wb_restr} on a sequence of smaller candidate sets.
At each iteration, we retain the support of the current barycenter and use dual information to
select the points to add to the next candidate set, analogously to the way column generation uses
dual information to select new variables.
The next section develops the dual geometry used to select these support points.

\section{The geometry of dual feasibility}
\label{sec:geom}
In this section we introduce the primal and dual LP formulations of~\cref{eq:wb_restr},
and relate dual feasibility of the restricted problem to dual feasibility of the unrestricted
problem.
We then connect the problem of finding the maximal dual violation in the unrestricted problem
to a Minkowski sum polytope in~$\bR^{d+1}$ constructed from the input atoms.
Finally, we conclude with a relation to Laguerre--Voronoi diagrams.

\subsection{Restricted and global dual feasibility}
Let $\Omega \coloneq \{ y_1, \dots, y_K \}$ be a fixed candidate support for the barycenter.
Then we can write~\cref{eq:wb_restr} as the LP
\begin{equation} \label{eq:wb_restr_prim_lp}
	\min_{\substack{
		\tm \ge 0 \\
		M^{(1)}, \dots, M^{(J)} \ge 0
	}}
	\Bigl\{
		\sum_{j=1}^J w_j \ip{C^{(j)}}{M^{(j)}}
		\Bigm|
		M^{(j)} \ones = m_j, \ (M^{(j)})^\top \ones = \tm, \ j \in [J]
	\Bigr\}.
\end{equation}
Here~$\tm$ is the vector of barycenter masses on~$\Omega$, and~$M^{(j)}$ is the transport matrix
from~$\mu_j$ to the barycenter, with costs $C^{(j)}_{i_j, k} \coloneq \norm{x_{j, i_j} - y_k}_2^2$.
The symbol~$\ones$ denotes a vector of ones and~$\ip{\cdot}{\cdot}$ the Frobenius inner product.
To obtain the dual of~\cref{eq:wb_restr_prim_lp}, we relax the row
constraints~$M^{(j)} \ones = m_j$ with multipliers~$w_j \lambda_j \in \bR^{n_j}$ and set
$\lambda \coloneq (\lambda_1^\top, \dots, \lambda_J^\top)^\top \in \bR^N$.
With $D(\lambda) \coloneq \sum_{j=1}^J w_j \ip{m_j}{\lambda_j}$, we can write the Lagrangian as
\[
    D(\lambda) + \sum_{k=1}^K \sum_{j=1}^J w_j \sum_{i_j=1}^{n_j}
    M^{(j)}_{i_j, k} \bigl( \norm{x_{j, i_j} - y_k}_2^2 - \lambda_{j, i_j} \bigr).
\]
For fixed~$\tm \ge 0$, minimizing over~$M^{(j)} \ge 0$ subject to~$(M^{(j)})^\top \ones = \tm$
separates across~$j$ and~$k$ and gives $D(\lambda) + \sum_{k=1}^K \tm_k s^{(\lambda)}(y_k)$,
where
\[
	s_i^{(\lambda)}(y) \coloneq \sum_{j=1}^J w_j
	\bigl( \norm{x_{j, i_j} - y}_2^2 - \lambda_{j, i_j} \bigr),
	\quad
	s^{(\lambda)}(y) \coloneq \min_{i \in \cI} s_i^{(\lambda)}(y).
\]
Minimizing further over~$\tm \ge 0$ enforces~$s^{(\lambda)}(y_k) \ge 0$ for all~$k \in [K]$,
yielding the dual problem
\begin{equation} \label{eq:wb_restr_dual_lp}
	\max_\lambda
	\bigl\{
		D(\lambda)
		\bigm|
		s^{(\lambda)}(y_k) \ge 0, \ k \in [K]
	\bigr\}.
\end{equation}
We refer to~$s_i^{(\lambda)}(y)$ as the \emph{slack} of tuple~$i$ at~$y$, and to~$s^{(\lambda)}(y)$
as simply the slack at~$y$.
We refer to the function~$y \mapsto s^{(\lambda)}(y)$ as the \emph{slack envelope}, and write
$s_i^{(\lambda)} \coloneq s_i^{(\lambda)}(\hy_i)$ for the slack of tuple~$i$ at its center.

Writing $x_{j, i_j} - y = (x_{j, i_j} - \hy_i) + (\hy_i - y)$ and expanding the square in the
definition of~$s_i^{(\lambda)}(y)$, the cross
term $2 \ip{\sum_{j=1}^J w_j (x_{j, i_j} - \hy_i)}{\hy_i - y}$ vanishes
since~$\sum_{j=1}^J w_j = 1$ and $\hy_i = \sum_{j=1}^J w_j x_{j, i_j}$, giving
\begin{equation} \label{eq:slack_decomp}
	s_i^{(\lambda)}(y) = s_i^{(\lambda)} + \norm{y - \hy_i}_2^2.
\end{equation}

Restricting the barycenter to~$\cS$ preserves its optimal value~$\hB$, so dual feasibility for the
unrestricted problem requires~$s^{(\lambda)}(y) \ge 0$ for all~$y \in \cS$.
Since~$s^{(\lambda)}(y) = \min_{i \in \cI} s_i^{(\lambda)}(y)$, swapping the minima and
applying~\cref{eq:slack_decomp} gives
\[
    s^{(\lambda)} \coloneq \min_{y \in \bR^d} s^{(\lambda)}(y)
    = \min_{i \in \cI} \min_{y \in \bR^d} s_i^{(\lambda)}(y)
    = \min_{i \in \cI} s_i^{(\lambda)}.
\]
In particular, the minimum slack over~$\bR^d$ is attained at a tuple center~$\hy_i \in \cS$, so
the constraint holds on~$\cS$ if and only if it holds throughout~$\bR^d$.
Taking~$\Omega = \cS$ in~\cref{eq:wb_restr_dual_lp} therefore gives the unrestricted dual
\begin{equation} \label{eq:wb_unrestr_dual_lp}
    \max_\lambda
    \bigl\{
        D(\lambda)
        \bigm|
        s^{(\lambda)}(y) \ge 0, \ y \in \bR^d
    \bigr\}.
\end{equation}

\begin{figure}[htbp]
	\centering
	\includegraphics{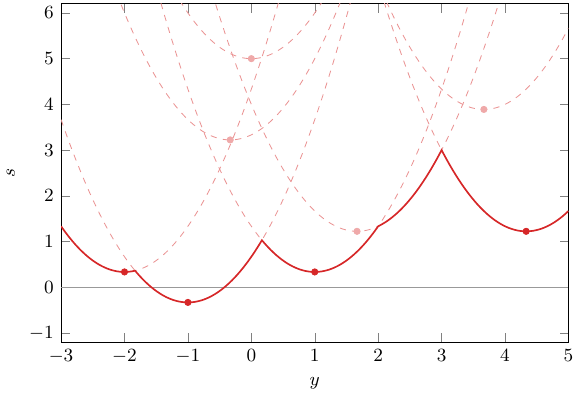}
	\caption{
		Slacks for two input measures supported on the atoms~$(-2, 1, 3)$ and~$(-2, 1, 5)$, with
		weights~$w_1 \coloneq 1/3$ and~$w_2 \coloneq 2/3$, and
		potentials $\lambda_1 \coloneq (-5, 3, 3)^\top$ and $\lambda_2 \coloneq (2, -2, -2)^\top$.
		The dashed curves are the tuple slacks~$y \mapsto s^{(\lambda)}_i(y)$, and the solid curve
		is the slack envelope~$y \mapsto s^{(\lambda)}(y)$.
		Dots mark the points~$(\hy_i, s^{(\lambda)}_i)$.
		Eight of nine such points are visible in the figure.
	}
	\label{fig:ex_slack_funs}
\end{figure}

We call potentials with~$s^{(\lambda)} \ge 0$ \emph{globally feasible}.
Every such~$\lambda$ gives a lower bound~$D(\lambda) \le \hB$.
\Cref{fig:ex_slack_funs} shows a one-dimensional example of the slacks.
Here, the minimizer is the tuple center~$\hy_{(2, 1)} = -1$, with a value of~$-1/3$,
meaning the constraint of~\cref{eq:wb_unrestr_dual_lp} is violated.

\subsection{Lifted Minkowski sums and vertex enumeration}
\label{sec:lift_mink_sum}
To compute~$s^{(\lambda)} = \min_{i \in \cI} s_i^{(\lambda)}$ without enumerating
all~$\abs{\cI}$ tuples, we set~$y = 0$ in~\cref{eq:slack_decomp} to obtain
$s_i^{(\lambda)} = s_i^{(\lambda)}(0) - \norm{\hy_i}_2^2$.
Both~$\hy_i$ and~$s_i^{(\lambda)}(0)$ are sums over the marginals, so we lift each atom into
$\bR^{d+1}$ by
\[
	p_{j, i_j}^{(\lambda)}
	\coloneq
	w_j
	\begin{pmatrix}
		x_{j, i_j} \\
		\norm{x_{j, i_j}}_2^2 - \lambda_{j, i_j}
	\end{pmatrix},
	\quad
	\cP_j^{(\lambda)}
	\coloneq
	\conv \bigl\{ p_{j, i_j}^{(\lambda)} \bigm| i_j \in [n_j] \bigr\},
\]
where~$\conv$ denotes the convex hull.
For a tuple~$i \in \cI$, the sum of its lifted atoms is
\[
	\ell_i^{(\lambda)}
	\coloneq
	\sum_{j=1}^J p_{j, i_j}^{(\lambda)}
	=
	\begin{pmatrix}
		\hy_i \\
		s_i^{(\lambda)}(0)
	\end{pmatrix},
\]
and we refer to this as the \emph{lift} of tuple~$i$.
Defining $f(p) \coloneq h - \norm{y}_2^2$ for $p = (y^\top, h)^\top \in \bR^{d+1}$, we
have $f(\ell_i^{(\lambda)}) = s_i^{(\lambda)}$.

\begin{figure}[htbp]
	\centering
	\includegraphics{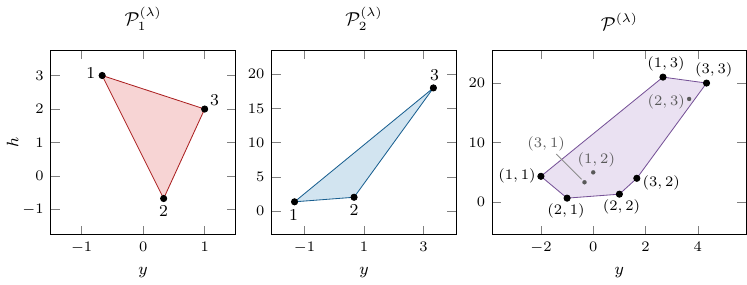}
	\caption{
		The lifted polytopes for the instance in~\cref{fig:ex_slack_funs}.
		The first two panels show the marginal polytopes, with lifted atoms~$p_{j, i_j}^{(\lambda)}$
		labeled by~$i_j$, and the last panel shows their Minkowski sum and the nine tuple
		lifts~$\ell_i^{(\lambda)}$, labeled by~$i$.
		Six are vertices, and the three gray points are interior.
	}
	\label{fig:ex_mink_sum}
\end{figure}

Let $\cP^{(\lambda)} \coloneq \conv \{ \ell_i^{(\lambda)} \mid i \in \cI \}$.
Since convex hulls commute with Minkowski sums~\cite[Theorem~1.1.2]{schneider1993convex},
$\cP^{(\lambda)} = \sum_{j=1}^J \cP_j^{(\lambda)}$.
This expresses~$\cP^{(\lambda)}$ in terms of~$N$ lifted points, although its definition
involves~$\abs{\cI}$ tuple lifts.
\Cref{fig:ex_mink_sum} illustrates this construction for the example
in~\cref{fig:ex_slack_funs}.

Since $f$ is concave it attains its minimum on~$\cP^{(\lambda)}$ at a
vertex~\cite[Theorem~3.4.7]{bazaraa2006nonlinear}.
Every vertex is a tuple lift by the definition of~$\cP^{(\lambda)}$.
Write~$\ext \cP^{(\lambda)}$ for the vertices of the polytope and~$\uext \cP^{(\lambda)}$ for its
\emph{lower-hull vertices}, meaning those vertices~$(y^\top, h)^\top$ that are also minimizing~$h$
over~$\cP^{(\lambda)}$ for this fixed~$y$.
At fixed~$y$, $f$ is increasing in~$h$, so a minimizing vertex lies on the lower hull.
Therefore we have
\begin{equation} \label{eq:lower_hull_min}
	s^{(\lambda)} = \min_{i \in \cI} s_i^{(\lambda)}
	= \min_{p \in \uext \cP^{(\lambda)}} f(p).
\end{equation}
In the right panel of~\cref{fig:ex_mink_sum}, five of the nine tuple lifts are lower-hull
vertices, so five evaluations of~$f$ suffice.
The vertex labeled~$(2, 1)$ is $\ell_{(2, 1)}^{(\lambda)} = (-1, 2/3)^\top$ and
gives $f(\ell_{(2, 1)}^{(\lambda)}) = 2/3 - 1 = -1/3$, the minimum slack
in~\cref{fig:ex_slack_funs}.

Even though~$\abs{\cI} = \prod_{j=1}^J n_j$ can be exponentially large, $\cP^{(\lambda)}$ has
only polynomially many vertices in fixed dimension.
\begin{proposition} \label{prop:vert_bnd}
	For fixed~$d$,
	\[
		\abs[\big]{\ext \cP^{(\lambda)}} \in \cO(N^d).
	\]
\end{proposition}
\begin{proof}
	By~\cite[Proposition~2.7 and Theorem~3.7]{montufar2022sharp} applied to a bias-free maxout layer
	with~$d + 1$ inputs and ranks~$n_1, \dots, n_J$,
	\[
		\abs[\big]{\ext \cP^{(\lambda)}}
		\le
		\binom{J - 1}{d} + \sum_{k=0}^{d} \sum_{\substack{S \subseteq [J] \\ \abs{S} = k}}
		\prod_{j \in S} (n_j - 1)
		\le
		N^d + \sum_{k=0}^{d} N^k
		\le
		(d + 2) N^d,
	\]
	using~$J \le N$ and~$\sum_{j=1}^J (n_j - 1) \le N$.
\end{proof} 

To evaluate~\cref{eq:lower_hull_min}, we enumerate the vertices of~$\cP^{(\lambda)}$.
We start from a small convex hull inside~$\cP^{(\lambda)}$ and enlarge it iteratively, as in the
Quickhull algorithm~\cite{barber1996quickhull}.
The procedure finds vertices by maximizing~$\ip{q}{p}$ over the Minkowski sum~$\cP^{(\lambda)}$
for a direction~$q \in \bR^{d+1}$, which can be done separately over the marginal polytopes by
choosing a tuple $\hi \coloneq (\hi_1, \dots, \hi_J)$ with
\[
    \hi_j \in \argmax_{i_j \in [n_j]} \, \ip{q}{p_{j, i_j}^{(\lambda)}}, \quad j \in [J].
\]
If several lifted atoms attain the maximum in a marginal, we choose the one whose coordinates are
lexicographically smallest.
We say a face of a polytope~$\cP$ is \emph{exposed} by~$q$ if it consists of all maximizers
of~$\ip{q}{p}$ over~$\cP$.
The sum~$\ell_{\hi}^{(\lambda)}$ of the chosen atoms is then the lexicographically smallest point of
the face exposed by~$q$, and hence a vertex.

To start the enumeration, we fix a tuple and take the convex hull~$\cH$ of its lift and all lifts
obtained by changing one of its indices.
There are at most~$N - J + 1$ such points, and the lift of any tuple can be obtained as an affine
combination of these by starting from the fixed tuple and summing the displacement in one index at
a time.
Thus~$\cH$ and~$\cP^{(\lambda)}$ have the same affine span, and we consider facets of~$\cH$ in this
common affine span.

To test a facet inequality~$\ip{q}{p} \le a$ of~$\cH$, we find a maximizing vertex in
direction~$q$ as above.
If the maximum exceeds~$a$, the maximizing vertex lies outside~$\cH$ and we enlarge the hull to
include it.
Otherwise the inequality holds throughout~$\cP^{(\lambda)}$.
When all facet inequalities of~$\cH$ hold throughout~$\cP^{(\lambda)}$, the two polytopes coincide.
Each insertion adds a new vertex of~$\cP^{(\lambda)}$, so there are at
most~$\abs[\big]{\ext \cP^{(\lambda)}}$ insertions.

By~\cref{eq:lower_hull_min}, it suffices to retain the lower-hull vertices.
Their projections onto the first~$d$ coordinates form the candidate
set~$\proj_d(\uext \cP^{(\lambda)})$ for the barycenter support used
in~\cref{sec:prop_algo}.

\subsection{Interlude: Connection with Laguerre--Voronoi diagrams}
For fixed~$y$, the term~$\norm{y}_2^2$ is common to all tuples in the tuple slacks, which
we see from
\begin{equation} \label{eq:slack_lift_ip}
	s_i^{(\lambda)}(y)
	=
	\norm{y}_2^2 - 2 \ip[\big]{(y^\top, -1/2)^\top}{\ell_i^{(\lambda)}},
	\quad i \in \cI, \ y \in \bR^d.
\end{equation}
Therefore, the tuples minimizing the slack at~$y$ are precisely those whose lifts lie on the face
exposed by~$(y^\top, -1/2)^\top$.

For marginal~$j$, the points where atom~$i_j$ uniquely minimizes the squared distance adjusted by
the dual potentials form an open \emph{Laguerre--Voronoi cell} (or
\emph{power cell})~\cite{aurenhammer1987power}:
\[
	\cC_{j, i_j}^{(\lambda)}
	\coloneq
	\Bigl\{
		y \in \bR^d
		\Bigm|
		\norm{x_{j, i_j} - y}_2^2 - \lambda_{j, i_j}
		< \norm{x_{j, k} - y}_2^2 - \lambda_{j, k}, \ k \in [n_j] \setminus \{ i_j \}
	\Bigr\}.
\]
Since the minimization decomposes across the marginals, the
intersection $\cC_i^{(\lambda)} \coloneq \bigcap_{j=1}^J \cC_{j, i_j}^{(\lambda)}$ is precisely
the set of points where tuple~$i$ uniquely attains the envelope.
We note three things:
(i)~ties between minimizing tuples occur on the cell boundaries;
(ii)~a cell can be empty; and
(iii)~a tuple with a nonempty cell can have its center in another cell.
In~\cref{fig:ex_slack_funs}, the center~$\hy_{(3, 2)} = 5/3$ lies
in~$\cC_{(2, 2)}^{(\lambda)}$, while $\cC_{(3, 2)}^{(\lambda)} = (2, 3)$.

We say that a tuple~$i \in \cI$ \emph{represents}~$p$ if~$\ell_i^{(\lambda)} = p$.
To identify the cell associated with a lower-hull vertex, we use the uniqueness of its
representing tuple.
\begin{proposition} \label{prop:vert_uniq}
	Every vertex of~$\cP^{(\lambda)}$ has a unique representing tuple.
\end{proposition}
\begin{proof}
	Let~$\hp \in \ext \cP^{(\lambda)}$ and choose a tuple~$i$ with~$\ell_i^{(\lambda)} = \hp$.
	There is a direction~$q$ that uniquely exposes~$\hp$, meaning that~$\hp$ is the unique
	maximizer of~$\ip{q}{p}$ over~$\cP^{(\lambda)}$~\cite{ziegler1995lectures}.
	Then
	\[
		\{ \hp \}
		=
		\argmax_{p \in \cP^{(\lambda)}} \, \ip{q}{p}
		=
		\sum_{j=1}^{J} \argmax_{p_j \in \cP_j^{(\lambda)}} \, \ip{q}{p_j}.
	\]
	Since the maximizing faces are nonempty and their Minkowski sum is a singleton, each face
	must be a singleton~$\{ \hp_j \}$.
	Thus $p_{j, i_j}^{(\lambda)} = \hp_j$.
	Since the atoms within each marginal are distinct, each~$\hp_j$ determines~$i_j$ uniquely,
	and hence~$i$ is unique.
\end{proof}

\begin{figure}[htbp]
	\centering
	\includegraphics{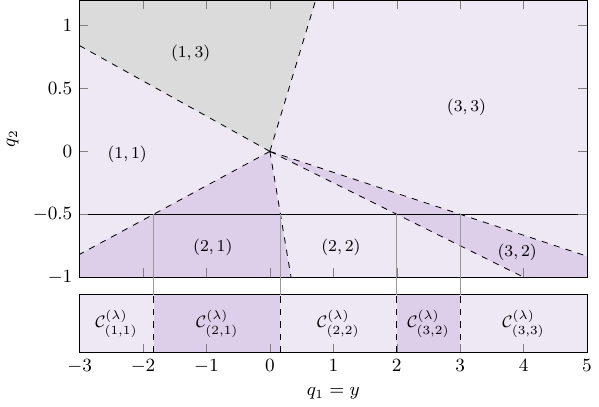}
	\caption{
		The interiors of the normal cones of the six vertices in the
		right panel of~\cref{fig:ex_mink_sum} (top).
		The solid line~$q_2 = -1/2$ intersects the five cones corresponding to lower-hull
		vertices, and identifying~$y = q_1$ gives the intersection cells~$\cC_i^{(\lambda)}$
		(bottom).
		Each cell is the range of~$y$ over which the corresponding tuple uniquely attains the
		slack envelope in~\cref{fig:ex_slack_funs}.
		The gray cone, corresponding to~$(1, 3)$, does not intersect the slice and hence has
		no associated nonempty cell.
	}
	\label{fig:ex_norm_cones}
\end{figure}

By~\cref{eq:slack_lift_ip} and~\cref{prop:vert_uniq}, $y \in \cC_i^{(\lambda)}$ if and
only if~$(y^\top, -1/2)^\top$ uniquely exposes~$\ell_i^{(\lambda)}$.
The directions~$q \in \bR^{d+1}$ that uniquely expose a vertex form 
the interior of its \emph{normal cone}~\cite[Example~7.3]{ziegler1995lectures}.
Hence, for a vertex~$\ell_i^{(\lambda)}$, the intersection of the
interior of its normal cone with the hyperplane~$q_{d + 1} = -1/2$ consists of the
points~$(y^\top, -1/2)^\top$ with~$y \in \cC_i^{(\lambda)}$, as illustrated
in~\cref{fig:ex_norm_cones}.
A vertex lies on the lower hull exactly when it is uniquely exposed by a direction with negative
last coordinate.
Since positive rescaling preserves the exposed point, such a direction can be normalized to have
last coordinate~$-1/2$, meaning the nonempty cells correspond exactly to the lower-hull vertices.

The nonempty cell intersections are the ones used in~\cite{altschuler2021wasserstein} to construct a
polynomial-time separation oracle for~\cref{eq:wb_unrestr_dual_lp}.
There, the intersections are enumerated using hyperplane
arrangements~\cite{edelsbrunner1986constructing}, and the oracle is used within the ellipsoid
method.
We obtain the same candidate tuples by enumerating the lower-hull vertices of the lifted Minkowski
sum, which avoids direct operations on hyperplane arrangements.
The distinction between the algorithms also lies in how we use these points in the outer loop, which
we describe in the next section.

\section{The proposed algorithm and its complexity}
\label{sec:prop_algo}
In this section, we combine the lifted Minkowski sum with a dual midpoint update to construct an
algorithm for~\cref{eq:wb} that halves the duality gap in each iteration.
Together with~\cref{prop:vert_bnd}, this yields an exact polynomial-time algorithm for rational
input in fixed dimension.

\subsection{The dual midpoint update}
The following lemma turns feasibility on finitely many points into global feasibility by averaging
with the current dual.
\begin{lemma} \label{lem:midpoint_feasibility}
	Let~$\pi$ be globally feasible for~\cref{eq:wb_unrestr_dual_lp}, and
	let $\Omega \supseteq \proj_d(\uext \cP^{(\pi)})$.
	If~$s^{(\lambda)}(y) \ge 0$ for every~$y \in \Omega$, then
	\[
		\pi^+ \coloneq \frac{\pi + \lambda}{2}
	\]
	is also globally feasible.
\end{lemma}
\begin{proof}
	Fix~$i \in \cI$.
	By~\cref{eq:slack_lift_ip}, minimizing the slack for~$\pi$ at~$\hy_i$ is equivalent to
	maximizing the linear functional with direction~$(\hy_i^\top, -1/2)^\top$ over~$\cP^{(\pi)}$.
	Since this direction has negative last coordinate, its maximizing face is on the lower hull.
	We choose a vertex~$\ell_{\hi}^{(\pi)}$ of that face, meaning~$\hi$ is minimizing.
	Then $s_{\hi}^{(\pi)}(\hy_i) \le s_i^{(\pi)}(\hy_i) = s_i^{(\pi)}$.
	Feasibility of~$\pi$ gives~$s_{\hi}^{(\pi)} \ge 0$, and the hypothesis on~$\lambda$
	gives $s_i^{(\lambda)}(\hy_{\hi}) \ge s^{(\lambda)}(\hy_{\hi}) \ge 0$.
	Using~\cref{eq:slack_decomp}, we therefore obtain
	\[
		2 s_i^{(\pi^+)}
		= s_i^{(\pi)} + s_i^{(\lambda)}
		\ge s_{\hi}^{(\pi)}(\hy_i) + s_i^{(\lambda)}
		= s_{\hi}^{(\pi)} + \norm{\hy_i - \hy_{\hi}}_2^2 + s_i^{(\lambda)}
		= s_{\hi}^{(\pi)} + s_i^{(\lambda)}(\hy_{\hi}) \ge 0.
	\]
	Since~$i$ is arbitrary, $\pi^+$ is globally feasible.
\end{proof}

\begin{figure}[htbp]
	\centering
	\includegraphics{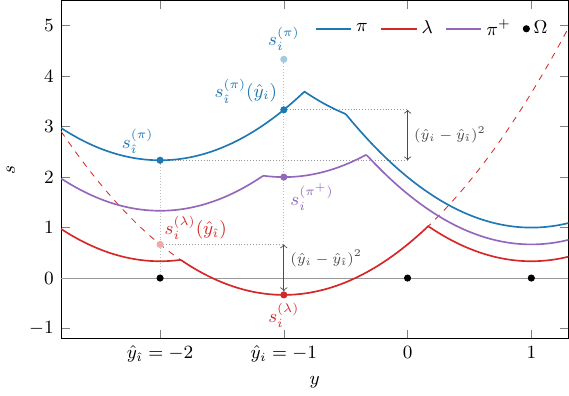}
	\caption{
		Illustration of the feasible midpoint update in~\cref{lem:midpoint_feasibility}, using
		the instance and~$\lambda$ from~\cref{fig:ex_slack_funs},
		with $\pi_1 \coloneq (-3, -3, -3)^\top$ and $\pi_2 \coloneq (-2, 0, -4)^\top$.
		Solid curves show the slack envelopes for~$\pi$ (blue), $\lambda$ (red), and~$\pi^+$
		(purple), and black dots mark $\Omega = \proj_d(\uext \cP^{(\pi)})$ in the plotted
		interval.
		The dashed red curve extends the tuple slack~$y \mapsto s_i^{(\lambda)}(y)$
		for~$i = (2, 1)$.
	}
	\label{fig:ex_midpoint}
\end{figure}

\Cref{fig:ex_midpoint} illustrates the proof for~$i = (2, 1)$ at~$\hy_i = -1$.
At this point, the blue envelope~$s^{(\pi)}$ is attained by~$\hi = (1, 1)$ with
center~$\hy_{\hi} = -2 \in \Omega$.
Since~$s_{\hi}^{(\pi)} \ge 0$, and the blue envelope rises by~$(\hy_i - \hy_{\hi})^2$ from
$s_{\hi}^{(\pi)}$ to $s_{\hi}^{(\pi)}(\hy_i) \le s_i^{(\pi)}$, the value~$s_i^{(\pi)}$ lies at
least~$(\hy_i - \hy_{\hi})^2$ above zero.
Since $s_i^{(\lambda)}(\hy_{\hi}) \ge s^{(\lambda)}(\hy_{\hi}) \ge 0$, the equal
rise~$(\hy_i - \hy_{\hi})^2$ of the red tuple slack keeps~$s_i^{(\lambda)}$ at
most~$(\hy_i - \hy_{\hi})^2$ below zero, so their midpoint~$s_i^{(\pi^+)}$ remains nonnegative.

We now take~$\hlambda$ to be optimal dual potentials on~$\Omega$.
Strong duality then gives a bound on the gap after the midpoint update.
\begin{theorem} \label{thm:gap_halving}
	Let~$\nu$ be a finitely supported probability measure, let~$\pi$ be feasible
	for~\cref{eq:wb_unrestr_dual_lp}, and let~$\Omega \subseteq \bR^d$ be a finite set
	satisfying $\Omega \supseteq \supp \nu \cup \proj_d(\uext \cP^{(\pi)})$.
	Let~$\hnu^+$ solve~\cref{eq:wb_restr} on~$\Omega$, and let~$\hlambda$ solve its
	dual~\cref{eq:wb_restr_dual_lp}.
	Then the midpoint $\pi^+ \coloneq \tfrac{1}{2} (\pi + \hlambda)$ is feasible
	for~\cref{eq:wb_unrestr_dual_lp}, and
	\[
		B(\hnu^+) - D(\pi^+)
		\le
		\tfrac{1}{2} \bigl( B(\nu) - D(\pi) \bigr).
	\]
\end{theorem}
\begin{proof}
	The midpoint is feasible by~\cref{lem:midpoint_feasibility}.
	Since~$\supp \nu \subseteq \Omega$, the measure~$\nu$ is feasible for the restricted problem, so
	optimality gives~$B(\hnu^+) \le B(\nu)$.
	Strong duality gives~$B(\hnu^+) = D(\hlambda)$.
	By linearity of~$D$ and the midpoint rule,
	\[
		B(\hnu^+) - D(\pi^+)
		=
		\tfrac{1}{2} \bigl( B(\hnu^+) - D(\pi) \bigr)
		\le
		\tfrac{1}{2} \bigl( B(\nu) - D(\pi) \bigr).
	\]
\end{proof}

Next, we use this gap-halving result to construct an algorithm for solving~\cref{eq:wb}.
Let \textsc{RestrictedBarycenter} be a routine that solves~\cref{eq:wb_restr} and its
dual~\cref{eq:wb_restr_dual_lp} on~$\Omega$, returning an optimal measure and dual potentials.
Moreover, we call~$\nu$ \emph{$\varepsilon$-optimal} if~$B(\nu) - \hB \le \varepsilon$.
The full proposed algorithm is given in~\cref{alg:prop_algo}.
\begin{algorithm}[htbp]
	\caption{
		Dual midpoint algorithm for discrete~$2$-Wasserstein barycenters.
	}
	\label{alg:prop_algo}
	\algrenewcommand\algorithmicrequire{\textbf{Input:}}
	\algrenewcommand\algorithmicensure{\textbf{Output:}}
	\begin{algorithmic}[1]
		\Require Discrete measures~$\mu_1, \dots, \mu_J$, weights~$w$,
			and tolerance~$\varepsilon > 0$.
		\Ensure An~$\varepsilon$-optimal solution~$\nu$ to~\cref{eq:wb}.
		\State $\pi \gets 0$, $\Omega \gets \varnothing$
		\Repeat
			\State $\Omega \gets \Omega \cup \proj_d(\uext \cP^{(\pi)})$
			\State $(\nu, \hlambda) \gets \Call{RestrictedBarycenter}{\Omega}$
				\Comment{Solves~\cref{eq:wb_restr} and \cref{eq:wb_restr_dual_lp}.}
			\State $\Omega \gets \supp \nu$
			\State $\pi \gets \tfrac{1}{2} (\pi + \hlambda)$
		\Until{$B(\nu) - D(\pi) \le \varepsilon$}
		\State \Return $\nu$
	\end{algorithmic}
\end{algorithm}
\Cref{alg:prop_algo} starts from~$\Omega \coloneq \varnothing$ and globally feasible
potentials~$\pi \coloneq 0$.
Each restricted solve returns a measure~$\nu$ optimal on the current set~$\Omega$, and we retain
its support for the next iteration.
In~\cref{sec:poly_time}, we analyze the running time of~\cref{alg:prop_algo}.

\subsection{Polynomial running time}
\label{sec:poly_time}
Now we prove that~\cref{alg:prop_algo} computes an exact Wasserstein barycenter in
polynomial time for rational input.
Fix~$d$, and let~$L$ be the total binary encoding length of the rational input.
We represent each rational number by an integer numerator and a positive integer denominator
written in binary.
At each iteration we compute a basic optimal solution of~\cref{eq:wb_restr_prim_lp} and an optimal
dual solution of polynomial encoding length.
Such solutions can be obtained in polynomial time by rational linear
programming~\cite{khachiyan1980polynomial, schrijver1986theory}.

\begin{theorem} \label{thm:poly_time}
	For fixed~$d$, rational input of binary encoding length~$L$, and~$\varepsilon \coloneq 2^{-b}$
	with~$b \in \mathbb{N}$, \cref{alg:prop_algo} returns an~$\varepsilon$-optimal barycenter in
	time polynomial in~$L$ and~$b$.
\end{theorem}
\begin{proof}
	At iteration~$t$, let~$\hnu_t$ and~$\hlambda_t$ denote the optimal measure and dual potentials
	on the current candidate set, and let~$\pi_t$ denote the potentials after the midpoint update.
	We bound the total running time in three steps:

	\paragraph{Step 1: Problem size and encoding length}
	The basic optimal primal solution
	gives~$\abs{\supp \hnu_t} \le r$~\cite[Corollary~1]{borgwardt2022lpbased}.
	Since~$r \le N$, \cref{prop:vert_bnd} gives~$\abs{\Omega} \in \cO(N^d)$ at each
	solve.
	Moreover, since every point in~$\Omega$ is a weighted sum of input atoms, the
	LP~\cref{eq:wb_restr_prim_lp} on~$\Omega$ has polynomial size and encoding length.
	The LP solve therefore returns~$\hnu_t$, $\hlambda_t$, and~$B(\hnu_t) = D(\hlambda_t)$ with
	encoding lengths polynomial in~$L$.
	Finally, the dual update gives~$\pi_t$ an encoding length polynomial in~$t$ and~$L$.

	\paragraph{Step 2: Cost per iteration}
	We use the vertex enumeration procedure from~\cref{sec:lift_mink_sum}.
	The initial hull has at most~$N - J + 1$ vertices, and each insertion adds a new vertex.
	\Cref{prop:vert_bnd} thus implies that the number of insertions and the number of
	vertices of every intermediate hull are polynomial in~$L$.
	In fixed dimension, the facet-defining inequalities of each hull can be computed in polynomial
	time in~$L$ and~$t$~\cite[Theorems~3.3 and~10.2]{schrijver1986theory}.
	To test each facet inequality, we find a maximizing vertex by examining the~$N$ lifted atoms.
	Each test takes time polynomial in~$L$ and~$t$.
	We conclude that the full vertex enumeration takes time polynomial in~$L$ and~$t$.
	Selecting the lower-hull vertices, solving the LP on~$\Omega$, and evaluating the gap also have
	polynomial cost, meaning each iteration takes time polynomial in~$L$ and~$t$.

	\paragraph{Step 3: Number of iterations}
	Let $\Delta \coloneq \operatorname{diam} \bigl( \bigcup_{j=1}^J \supp \mu_j \bigr)$ be the
	diameter of the union of the input supports.
	Every point in~$\Omega$ lies in their convex hull, whose diameter is also~$\Delta$.
	Hence~$B(\hnu_1) \le \Delta^2$.
	Write $G_t \coloneq B(\hnu_t) - D(\pi_t)$.
	Since~$\pi_0 = 0$ and~$D(\hlambda_1) = B(\hnu_1)$, the first gap is~$G_1 = B(\hnu_1)/2$.
	\Cref{thm:gap_halving} therefore gives~$G_t \le 2^{-t} \Delta^2$.
	As $\log_2(1 + \Delta^2) \in \cO(L)$, at most~$\cO(L + b)$ iterations suffice.
	The total computational cost is thus polynomial in $L$ and $b$, and weak duality
	gives~$B(\nu) - \hB \le \varepsilon$.
\end{proof}

Finally, setting the accuracy~$\varepsilon$ small enough gives us exact optimality.
\begin{corollary}
	For fixed~$d$, an exact optimal barycenter can be computed in polynomial time from rational
	input.
\end{corollary}
\begin{proof}
	There is a polynomial~$p$ such that the denominators of every~$B(\hnu_t)$ and of~$\hB$ are at
	most~$2^{p(L)}$.
	For~$B(\hnu_t)$, this follows from the encoding bounds in the proof
	of~\cref{thm:poly_time}.
	For~$\hB$, choose an optimal barycenter supported on at most~$r$ points of~$\cS$, as
	in~\cref{sec:prob_form}.
	Each of these points is a weighted sum of input atoms and has encoding length polynomial in~$L$.
	On this support, the coupled LP~\cref{eq:wb_restr_prim_lp} has polynomial encoding length and
	optimal value~$\hB$.
	Evaluating the objective at a basic optimal solution therefore shows that~$\hB$ has polynomial
	encoding length.
	By rational arithmetic, distinct such values must differ by at least~$2^{-2p(L)}$.
	With~$b \coloneq 2p(L) + 1$, \cref{thm:poly_time}
	gives $0 \le B(\nu) - \hB \le 2^{-b} < 2^{-2p(L)}$, so~$B(\nu) = \hB$.
	Since~$b$ is polynomial in~$L$, the full computation of an exact optimal barycenter can
	be done in polynomial time.
\end{proof}

\section{A practical algorithm}
\label{sec:practical_algo}
The two computational bottlenecks in~\cref{alg:prop_algo} are solving the restricted problem
on~$\Omega$ and enumerating the vertices of the lifted polytope.
Firstly, for~$K \coloneq \abs{\Omega}$, the LP~\cref{eq:wb_restr_prim_lp} has~$N + JK$ constraints
and~$K(N + 1)$ variables, and becomes expensive to solve directly as~$K$ grows.
To address this, we solve an equivalent multimarginal optimal transport LP with only~$N$
constraints by column generation, and stop early once the inner duality gap is a fixed fraction
of the outer gap.
Secondly, by~\cref{prop:vert_bnd}, the lifted polytope can have~$\cO(N^d)$ vertices, making full
enumeration costly as~$d$ grows.
We address this with spatial branch and bound, which provides an approximate global dual bound and
finds additional candidate points for the support without full vertex enumeration.

\subsection{Column generation for the restricted problem}
We use a multimarginal optimal transport LP and column generation in place
of~\cref{eq:wb_restr_prim_lp}.
Each column of the multimarginal optimal transport LP represents a tuple~$i \in \cI$, and its
variable~$M_i \ge 0$ is the mass assigned to the tuple center~$\hy_i$.
We call~$M \coloneq (M_i)_{i \in \cI}$ a \emph{feasible plan} if it is nonnegative and has
marginals~$P_j(M) = m_j$ for all~$j \in [J]$, where
\[
	\bigl( P_j(M) \bigr)_k \coloneq
	\sum_{\substack{
		i \in \cI \\
		i_j = k
	}} M_i.
\]
The cost of assigning mass to~$\hy_i$
is $C_i \coloneq \sum_{j=1}^J w_j \norm{x_{j, i_j} - \hy_i}_2^2$.
The standard multimarginal optimal transport
formulation~\cite{agueh2011barycenters, anderes2016discrete} of~\cref{eq:wb} can then be written as
\[
	\hB = \min_{M \ge 0}
	\bigl\{
		\ip{C}{M}
		\bigm|
		P_j(M) = m_j, \ j \in [J]
	\bigr\}.
\]

Fix a candidate support~$\Omega$.
By~\cref{eq:slack_decomp} with zero potentials, the least cost of assigning tuple~$i$ to a
point of~$\Omega$ is
\begin{equation} \label{eq:restr_tuple_cost}
	C_i^{(\Omega)}
	\coloneq \min_{y \in \Omega} \sum_{j=1}^J w_j \norm{x_{j, i_j} - y}_2^2
	= C_i + \min_{y \in \Omega} \, \norm{\hy_i - y}_2^2.
\end{equation}
Note that taking~$\Omega = \cS$ gives~$C_i^{(\cS)} = C_i$ for every~$i$.
We consider the multimarginal optimal transport LP
\begin{equation} \label{eq:restr_tuple_lp}
	\min_{M \ge 0}
	\bigl\{
		\ip{C^{(\Omega)}}{M}
		\bigm|
		P_j(M) = m_j, \ j \in [J]
	\bigr\}
\end{equation}
and prove that it has the same optimal value as~\cref{eq:wb_restr_prim_lp}.
\begin{proposition}
	Problems~\cref{eq:wb_restr_prim_lp,eq:restr_tuple_lp} have the same optimal value.
\end{proposition}
\begin{proof}
	We prove that their dual problems are identical.
	The dual of~\cref{eq:restr_tuple_lp} maximizes~$D(\lambda)$ subject to
	\[
		\sum_{j=1}^J w_j \lambda_{j, i_j} \le C_i^{(\Omega)}, \quad i \in \cI.
	\]
	By~\cref{eq:restr_tuple_cost}, these inequalities hold if and only
	if~$s_i^{(\lambda)}(y) \ge 0$ for every~$i \in \cI$ and~$y \in \Omega$.
	Taking the minimum over~$i$ gives~$s^{(\lambda)}(y) \ge 0$ for every~$y \in \Omega$, so
	their duals are the same.
	Both primal problems are feasible and have finite optimal values, so the claim follows
	from strong duality.
\end{proof}

For any~$\Omega$, the LP~\cref{eq:restr_tuple_lp} has~$\abs{\cI}$ variables and~$N$ marginal
constraints of
rank~$r = N - J + 1$~\cite{appa2006multiindex}.
We apply column generation to this problem.
To this end, we let $\tcI \subseteq \cI$ denote the subset of tuples whose variables are allowed to
be nonzero in the restricted master problem (RMP), meaning $M_i > 0$ only if $i \in \tcI$.
We start with some feasible plan $M$, and set~$\tcI$ to be the tuples $i$ where $M_i > 0$.
Given RMP dual potentials~$\lambda$, the reduced cost of tuple~$i$ is
\[
	s_i^{(\lambda, \Omega)} \coloneq \min_{y \in \Omega} s_i^{(\lambda)}(y)
	= C_i^{(\Omega)} - \sum_{j=1}^J w_j \lambda_{j, i_j}.
\]
To price the columns, we use the fact that the minimization decomposes:
\begin{equation} \label{eq:restr_pricing}
	s^{(\lambda, \Omega)} \coloneq \min_{i \in \cI} s_i^{(\lambda, \Omega)}
	= \min_{k \in [K]} \sum_{j=1}^J w_j \min_{i_j \in [n_j]}
	\bigl( \norm{x_{j, i_j} - y_k}_2^2 - \lambda_{j, i_j} \bigr).
\end{equation}
For each~$k \in [K]$, we minimize by selecting one index from each marginal, so pricing all~$K$
points takes~$\cO(dNK)$ operations.

Suppose that we solve the RMP exactly and obtain dual potentials~$\hlambda$.
If~$s^{(\hlambda, \Omega)} \ge 0$, the RMP solution is optimal for~\cref{eq:restr_tuple_lp}.
Otherwise, $s_i^{(\hlambda, \Omega)} < 0$ for some~$i \notin \tcI$.
Adding at least one such tuple at each step gives finite termination since~$\cI$ is finite.

In each pricing step, we add at most~$N_{\mathrm{price}}$ new tuples, choosing those with the
most negative reduced costs.
We also generate columns heuristically by first forming a measure on~$\Omega$ that assigns
the mass~$M_i$ of each tuple~$i \in \tcI$ to the point in~$\Omega$ closest to~$\hy_i$, and then
solving~$J$ bimarginal optimal transport problems between the resulting measure and the
input marginals.
To reduce computational cost, if the resulting measure has more than~$N_{\mathrm{glue}}$ support
points, we sample $N_{\mathrm{glue}}$ of them without replacement with probabilities proportional
to their masses and renormalize.
At each point in $\Omega$, we glue the resulting plans by the multimarginal northwest corner
rule~\cite[Algorithm~4.2]{friesecke2023gencol} to produce a set of tuples which we add to $\tcI$.
The idea of using bimarginal transports as a subproblem in the computation of barycenters also
appears in~\cite[Sections~3.1--3.2]{lindheim2023simple}
and~\cite[Remark~3.4]{alvarez-esteban2016fixedpoint}.

Rather than solving~\cref{eq:restr_tuple_lp} to optimality, we stop column generation early once
the duality gap is below a prespecified tolerance.
For any potentials~$\lambda$ and scalar~$t$, we have
\begin{equation} \label{eq:dual_shift}
	s_i^{(\lambda + t \ones)}(y)
	= s_i^{(\lambda)}(y) - t \sum_{j=1}^J w_j
	= s_i^{(\lambda)}(y) - t.
\end{equation}
Taking~$t = s^{(\lambda, \Omega)}$ makes the minimum slack on~$\Omega$ zero, so the shifted
potentials~$\lambda + s^{(\lambda, \Omega)} \ones$ are feasible on~$\Omega$ and give a lower bound
in each iteration.
For any feasible plan~$M$, the
difference~$\ip{C^{(\Omega)}}{M} - D(\lambda + s^{(\lambda, \Omega)} \ones)$ therefore bounds the
suboptimality of~$M$ on~$\Omega$.

The routine~\textsc{ColumnGeneration} takes a candidate support~$\Omega$, an initial feasible plan,
potentials feasible on~$\Omega$, and a gap tolerance~$\tau \ge 0$.
Starting from the initial pair, it keeps the feasible plan~$M$ with the smallest restricted cost
and the $\Omega$-feasible potentials~$\lambda$ with the largest dual objective seen so far,
returning~$(M, \lambda)$ once~$\ip{C^{(\Omega)}}{M} - D(\lambda) \le \tau$.

For the unrestricted problem, we form the measure~$\nu^{(M)}$ by placing the mass~$M_i$ of each
tuple~$i$ at its center~$\hy_i$.
Note here that its support can extend beyond~$\Omega$.
Since~$M$ induces a coupling between each~$\mu_j$ and~$\nu^{(M)}$, and~$C_i \le C_i^{(\Omega)}$
by~\cref{eq:restr_tuple_cost}, we have
\[
	B(\nu^{(M)}) \le \ip{C}{M} \le \ip{C^{(\Omega)}}{M}.
\]
Thus~$\ip{C}{M}$ lets us bound the suboptimality of~$\nu^{(M)}$ without evaluating~$B(\nu^{(M)})$,
which would require solving~$J$ bimarginal optimal transport problems.

\subsection{Dual repair via spatial branch and bound}
Given potentials~$\lambda$ feasible on~$\Omega$, we seek a lower bound~$\us \le s^{(\lambda)}$
on the minimum slack over the whole space.
By~\cref{eq:dual_shift}, any such bound gives globally feasible
potentials $\pi \coloneq \lambda + \us \ones$ with dual value~$D(\pi) = D(\lambda) + \us$.

We start with a box containing all tuple centers.
For a box~$\cB$ with center~$c$ and half-diagonal length~$R$, we choose a minimizing atom in
each marginal at~$c$, as in~\cref{eq:restr_pricing}.
The resulting tuple~$\hi$ satisfies $s_{\hi}^{(\lambda)}(c) = s^{(\lambda)}(c)$.
For every tuple with center in~$\cB$, \cref{eq:slack_decomp} gives the lower bound
\[
	\us_{\cB} \coloneq s^{(\lambda)}(c) - R^2
	\le s_i^{(\lambda)}(c) - \norm{c - \hy_i}_2^2 = s_i^{(\lambda)}.
\]
At the tuple's own center, its slack~$s_{\hi}^{(\lambda)}$ gives an upper bound on the global
minimum, even if~$\hy_{\hi}$ lies outside~$\cB$.
We denote the smallest such value found so far by~$\os$.

We discard a box if~$\us_{\cB} \ge \os$ and bisect remaining boxes along their longest side
in order of increasing lower bounds.
For each child, we retain the larger of its own lower bound and its parent's.
If~$\mathcal{A}$ is the set of active boxes, then
\[
	\us \coloneq \min \Bigl\{ \os, \min_{\cB \in \mathcal{A}} \us_{\cB} \Bigr\}
	\le s^{(\lambda)} \le \os,
\]
where~$\us = \os$ if all boxes have been discarded.
For a search tolerance~$\sigma > 0$, we stop when~$\os - \us \le \sigma$.
The routine~\textsc{SpatialBranchAndBound} returns~$\us$ and at most~$N_{\mathrm{pool}}$ tuple
centers.
We include the center of the tuple attaining~$\os$ and take the rest to be the first encountered
tuples with negative slack.
These points are candidates for the next support~$\Omega$.
By~\cref{eq:slack_lift_ip}, evaluating~$s^{(\lambda)}$ at each box center~$c$ is equivalent to
maximizing~$\ip[\big]{(c^\top, -1/2)^\top}{p}$ over~$p \in \cP^{(\lambda)}$, so the search
selectively explores the lower hull without enumerating all of its vertices.

\subsection{The outer iteration}
For every feasible plan~$M$ and globally feasible potentials~$\pi$, we have
\[
	D(\pi) \le \hB \le B(\nu^{(M)}) \le \ip{C}{M}.
\]
We sort the atoms of each measure lexicographically by their coordinates and initialize~$M$
by the multimarginal northwest corner rule.
If the input measures coincide, this rule couples each atom with itself,
giving~$\ip{C}{M} = D(0) = 0$.
\Cref{alg:practical_algo} displays the proposed practical algorithm.

\begin{algorithm}[htbp]
	\caption{
		Practical algorithm for discrete~$2$-Wasserstein barycenters.
	}
	\label{alg:practical_algo}
	\algrenewcommand\algorithmicrequire{\textbf{Input:}}
	\algrenewcommand\algorithmicensure{\textbf{Output:}}
	\begin{algorithmic}[1]
		\Require Discrete measures~$\mu_1, \dots, \mu_J$, weights~$w$,
		tolerances~$\eta, \sigma > 0$, and $\varrho \in [0, 1)$.
		\Ensure A measure~$\nu^{(M)}$ satisfying~$B(\nu^{(M)}) \le (1 + \eta) \hB$.
		\State Initialize~$M$ by the northwest corner rule with lexicographic sorting.
		\State $\pi \gets 0$, $\tOmega \gets \varnothing$
		\While{$\ip{C}{M} - D(\pi) > \eta D(\pi)$}
			\State $\Omega \gets \supp \nu^{(M)} \cup \proj_d(\uext \cP^{(\pi)}) \cup \tOmega$
			\State $(M, \lambda) \gets
				\Call{ColumnGeneration}{\Omega, M, \pi,
					\varrho \bigl( \ip{C}{M} - D(\pi) \bigr)}$
			\State $(\us, \tOmega) \gets \Call{SpatialBranchAndBound}{\lambda, \sigma}$
			\State $\pi \gets \argmax_{\tilde{\pi} \in \{ (\pi + \lambda)/2, \,
				\lambda + \us \ones \}} D(\tilde{\pi})$
		\EndWhile
		\State \Return $\nu^{(M)}$
	\end{algorithmic}
\end{algorithm}

At every iteration, line~4 includes~$\proj_d(\uext \cP^{(\pi)})$ in~$\Omega$, so the
midpoint~$(\pi + \lambda)/2$ is globally feasible by~\cref{lem:midpoint_feasibility}.
Line~6 provides both the repaired dual~$\lambda + \us \ones$ and additional candidate
points~$\tOmega$ for the next iteration, and line~7 selects the dual candidate with the largest
objective value.

We stop the inner solve when the restricted gap of the updated plan~$M^+$ and restricted dual
potentials~$\lambda$ is at most a fraction~$\varrho$ of the current outer gap, that is, when
\begin{equation} \label{eq:restr_inexact_term}
	\ip{C^{(\Omega)}}{M^+} - D(\lambda)
	\le \varrho \bigl( \ip{C}{M} - D(\pi) \bigr).
\end{equation}
For a relative tolerance~$\eta$, we stop the outer iteration when
\[
	\ip{C}{M} - D(\pi) \le \eta D(\pi).
\]
Since~$B(\nu^{(M)}) \le \ip{C}{M}$ and~$D(\pi) \le \hB$, the returned measure
satisfies $B(\nu^{(M)}) \le (1 + \eta) \hB$.

We extend the gap bound of~\cref{thm:gap_halving} to inexact restricted solves:
\begin{proposition} \label{prop:inexact_gap_contr}
	Consider an iteration of~\cref{alg:practical_algo} starting from a feasible plan~$M$ and
	globally feasible potentials~$\pi$.
	If the restricted solve returns a feasible plan~$M^+$ with
	$\ip{C^{(\Omega)}}{M^+} \le \ip{C^{(\Omega)}}{M}$ and potentials~$\lambda$ feasible
	on~$\Omega$ satisfying~\cref{eq:restr_inexact_term}, then the updated potentials~$\pi^+$
	satisfy
	\[
		\ip{C}{M^+} - D(\pi^+)
		\le \frac{1 + \varrho}{2} \bigl( \ip{C}{M} - D(\pi) \bigr).
	\]
\end{proposition}
\begin{proof}
	By line~4, we have $\supp \nu^{(M)} \cup \proj_d(\uext \cP^{(\pi)}) \subseteq \Omega$.
	By~\cref{lem:midpoint_feasibility}, the midpoint~$(\pi + \lambda)/2$ is globally feasible, so
	line~7 gives $2 D(\pi^+) \ge D(\pi) + D(\lambda)$.
	Since~$\supp \nu^{(M)} \subseteq \Omega$, we have~$\ip{C^{(\Omega)}}{M} = \ip{C}{M}$, and
	hence
	\[
		\ip{C}{M^+} \le \ip{C^{(\Omega)}}{M^+} \le \ip{C}{M}.
	\]
	Combining these inequalities gives
	\[
		2 \bigl( \ip{C}{M^+} - D(\pi^+) \bigr)
		\le \ip{C}{M} - D(\pi) + \ip{C^{(\Omega)}}{M^+} - D(\lambda).
	\]
	The claim then follows from~\cref{eq:restr_inexact_term}.
\end{proof}
In~\cref{alg:practical_algo}, the condition~$\ip{C^{(\Omega)}}{M^+} \le \ip{C^{(\Omega)}}{M}$ holds
by construction, since \textsc{ColumnGeneration} starts from~$M$ and keeps the feasible plan with
the smallest restricted cost seen.
Taking~$\varrho = 0$ in~\cref{eq:restr_inexact_term} recovers exact restricted solves and gives
the gap-halving bound.

In higher dimensions, where enumerating~$\uext \cP^{(\pi)}$ becomes impractical, we omit
$\proj_d(\uext \cP^{(\pi)})$ from line~4 and replace~$(\pi + \lambda)/2$ with~$\pi$ in line~7.
This drops the contraction guarantee of~\cref{prop:inexact_gap_contr}, but spatial branch and bound
still provides valid global lower bounds and candidate points.

\section{Numerical results}
\label{sec:num_res}

We denote the implementation of our algorithm from~\cref{sec:practical_algo} by MS and compare its
accuracy and runtime with three alternative solvers.
All problem instances have support in the unit cube~$[0, 1]^d$ and equal marginal weights
$w_j \coloneq 1 / J$.

\subsection{Experimental setup}
Here, we give the implementation details, the comparison methods, and how we evaluate and report
solutions in the numerical experiments.

\paragraph{Implementation and settings}
MS is implemented in Julia, using Quickhull.jl for vertex enumeration, JuMP and Gurobi for the
restricted master problems, and EnergyFlow.jl's network simplex solver for the bimarginal transport
problems.
All experiments were run on a MacBook Pro with an Apple M4 Pro chip and 24 gigabytes of memory.
For a controlled comparison, every solver was restricted to a single CPU thread.
The default MS parameters are listed in~\cref{tab:ms_defaults}.

\begin{table}[htbp]
	\centering
	\caption{Default parameters of the implementation.}
	\label{tab:ms_defaults}
	\begin{tabular}{ll}
		\toprule
		Setting                                                   & Default value \\
		\midrule
		Relative outer-gap tolerance~$\eta$                       & $10^{-6}$ \\
		Inner-gap fraction~$\varrho$                                 & $0.1$ \\
		Spatial branch-and-bound search tolerance~$\sigma$        & $10^{-9}$ \\
		Pool cap for spatial branch and bound~$N_{\mathrm{pool}}$ & $N$ \\
		Support cap for bimarginal heuristic~$N_{\mathrm{glue}}$  & $N$ \\
		Pricing batch limit~$N_{\mathrm{price}}$                  & $3N$ \\
		\bottomrule
	\end{tabular}
\end{table}

We use Gurobi's barrier method without crossover or presolve, with feasibility and optimality
tolerances of~$10^{-9}$.
At the start of each inner solve, we set the restricted master problem's barrier convergence
tolerance according to the requested inner gap.
Barrier solutions are in general not basic, so the returned measures can have more than~$r$ atoms.

\paragraph{Comparison methods}
We include three alternative solvers in our comparisons.
The first is the iterative Bregman projection (IBP) method~\cite{benamou2015iterative} with a
separable kernel~\cite{solomon2015convolutional}.
We use the implementation from OTT-JAX and discretize the space uniformly
into~$n_{\mathrm{grid}}$ grid points per dimension.
We rasterize the input measures onto this grid, add~$10^{-12}$ to each entry to avoid numerical
issues in the kernel computations, and renormalize each marginal.
The main parameters are~$n_{\mathrm{grid}}$ and the entropic regularization
parameter~$\varepsilon_{\mathrm{ent}}$.
While the OTT-JAX implementation is well suited to multicore and GPU acceleration on moderate grids,
the exponential~$n_{\mathrm{grid}}^d$ grid growth still limits this approach in higher dimensions.

The second is the interior-point method MAAIPM introduced in~\cite{ge2019interiorpoint}.
We use the authors' implementation on a regular grid of candidate support points.
We set the duality-gap tolerance to~$10^{-3}$, as smaller tolerances than this caused numerical
instabilities.
For this method, we vary only~$n_{\mathrm{grid}}$.

For the free-support problem, we use the power-diagram method in~\cite{altschuler2021wasserstein},
denoted PD, with the authors' implementation and default settings.

\paragraph{Evaluation and reporting}
All reported objective values are computed after the fact using~$B(\nu) = \sum_{j=1}^J w_j
\cW_2^2(\mu_j, \nu)$ directly, where the Wasserstein distances are computed by solving~$J$
bimarginal transport problems from the original input measures to the evaluated barycenter.

We use the lower bound~$\underline{B}$ from MS as the common reference for all relative errors and
report
\[
	\text{Relative error} \coloneq \frac{B(\nu) - \underline{B}}{\underline{B}}.
\]
Since~$\underline{B}$ is a valid lower bound, this is an upper bound on the relative suboptimality.
IBP timings exclude just-in-time compilation, MAAIPM timings exclude MATLAB process startup, and MS
timings exclude Julia process startup and compilation.

\subsection{Two-dimensional instances}
For the two-dimensional tests, MS runs~\cref{alg:practical_algo} with both vertex enumeration and
spatial branch and bound.

\subsubsection{Nested ellipses}
\begin{figure}[htbp]
	\centering
	\includegraphics{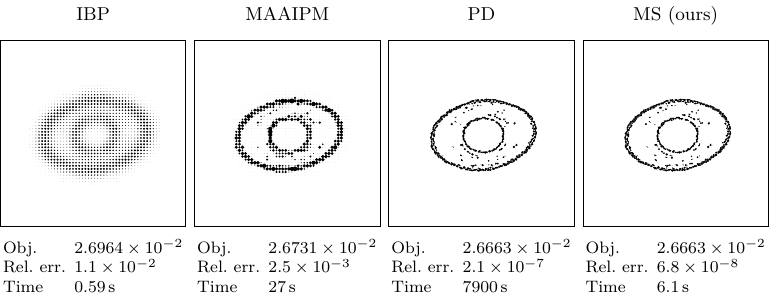}
	\caption{
		Barycenters of the nested ellipses in~\cref{fig:mean_vs_wb} with objective values,
		relative errors, and computational times for the different methods.
	}
	\label{fig:ellipses}
\end{figure}

We first compare the four methods on the ten nested-ellipse images shown
in~\cref{fig:mean_vs_wb}.
Each input measure is uniform on its occupied pixel centers, giving~$N = 1638$ atoms in total.
For the comparison in~\cref{fig:ellipses}, IBP and MAAIPM use a~$60 \times 60$ grid,
with $\varepsilon_{\mathrm{ent}} = 2^{-10}$ for IBP.

MS and PD attain nearly identical objective values, but MS takes~$6.1$ seconds compared with~$7900$
seconds for PD.
IBP is fastest at~$0.59$ seconds, with a relative error of about~$1.1\%$.
MAAIPM is more accurate at~$0.25\%$, but takes~$27$ seconds.

\subsubsection{Uniformly random point clouds}
\begin{figure}[htbp]
	\centering
	\includegraphics{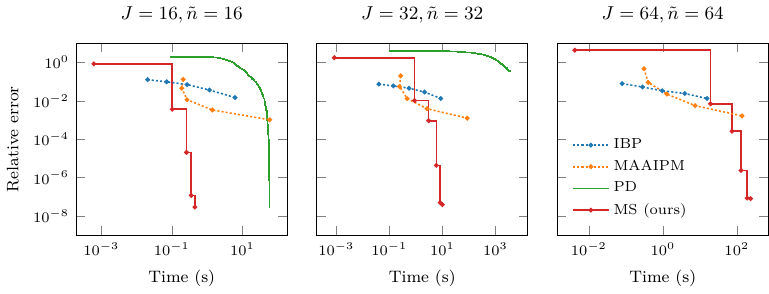}
	\caption{
		Relative error against solver time for uniformly random point clouds in two dimensions.
		The PD curve for~$J = \tn = 64$ is omitted since its final relative error is~$8.4$ at the
		time limit.
	}
	\label{fig:unif_rand_2d_plot}
\end{figure}

In this experiment we draw each marginal's~$\tn$ support points independently and uniformly from
$[0, 1]^2$.
Atom masses are also independent uniform draws from~$[0, 1]$, which are then normalized within each
marginal.
\Cref{fig:unif_rand_2d_plot} shows a comparison of the different methods in terms of
computation time and accuracy on three different instances with~$J = \tn \in \{ 16, 32, 64 \}$.
Here, a time limit of~$3600$ seconds was used per run.
From left to right, MAAIPM uses $n_{\mathrm{grid}} \in \{ 4, 8, 16, 32, 64 \}$, while IBP uses
$n_{\mathrm{grid}} = 64$ and~$\varepsilon_{\mathrm{ent}} \in \{ 2^{-2}, 2^{-4}, 2^{-6}, 2^{-8},
2^{-10} \}$.
Each IBP or MAAIPM point is a separate completed run, while the MS and PD curves show successive
recorded iterates.

Our method (MS) reaches relative errors below~$10^{-7}$ in four to five outer iterations.
PD reaches similar accuracy on the smallest instance, but remains at about~$34\%$ after~$3600$
seconds when~$J = \tn = 32$.
The largest tested MAAIPM grids and smallest IBP regularization have relative errors of
approximately~$0.10$--$0.16\%$ and~$1.3$--$1.5\%$, respectively.

\Cref{tab:unif_2d_table} varies~$J$ and~$\tn$ independently over~$\{ 16, 32, 64 \}$, using
ten instances per configuration and a~$300$-second limit per run.
Both grid methods use~$n_{\mathrm{grid}} = 64$, and IBP uses $\varepsilon_{\mathrm{ent}} = 2^{-10}$.
We report the arithmetic mean of the runtimes and the relative errors across the problem instances.
A run that exceeds the time limit contributes the time limit to the mean runtime and its best
available barycenter to the mean error.
Unlike MS and PD, the IBP and MAAIPM implementations do not return an intermediate barycenter when
terminated at the time limit.

\begin{table}[htbp]
	\centering
	\caption{
		Mean runtime and relative error for uniformly random point clouds in two dimensions.
		A dagger indicates that at least one run exceeded the~$300$-second time limit.
	}
	\label{tab:unif_2d_table}
	\small
	\begingroup
\newcommand{\resultgroup}[2]{\midrule\multirow{#2}{*}{$J = #1$}}
\setlength{\tabcolsep}{5pt}
\sisetup{exponent-product=\times, table-align-exponent=true}
\begin{tabular}{cr *{3}{r S[table-format=1.1e-2, print-zero-exponent=true]}}
\toprule
 & & \multicolumn{2}{c}{$\tn = 16$}
    & \multicolumn{2}{c}{$\tn = 32$}
    & \multicolumn{2}{c}{$\tn = 64$} \\
\cmidrule(lr){3-4} \cmidrule(lr){5-6} \cmidrule(lr){7-8}
 & Method
    & {Time} & {Rel. err.}
    & {Time} & {Rel. err.}
    & {Time} & {Rel. err.} \\
\resultgroup{16}{4} & IBP
    & \qty{5.2}{\second} & 1.5e-02
    & \qty{4.6}{\second} & 2.1e-02
    & \qty{3.9}{\second} & 2.7e-02 \\
 & MAAIPM
    & \qty{59}{\second} & 1.2e-03
    & \qty{64}{\second} & 1.6e-02
    & \qty{67}{\second} & 2.7e-03 \\
 & PD
    & \qty{57}{\second} & 2.7e-08
    & \qty{274}{\second} & 4.8e-08
    & \qty{300}{\second}\rlap{\textsuperscript{\dag}} & 2.7e+00 \\
 & MS (ours)
    & \qty{0.48}{\second} & 3.1e-08
    & \qty{1.3}{\second} & 5.0e-08
    & \qty{3.7}{\second} & 8.7e-08 \\
\resultgroup{32}{4} & IBP
    & \qty{9.8}{\second} & 1.1e-02
    & \qty{8.9}{\second} & 1.5e-02
    & \qty{7.9}{\second} & 1.8e-02 \\
 & MAAIPM
    & \qty{81}{\second} & 9.8e-04
    & \qty{89}{\second} & 1.5e-03
    & \qty{94}{\second} & 2.1e-03 \\
 & PD
    & \qty{300}{\second}\rlap{\textsuperscript{\dag}} & 1.5e-01
    & \qty{300}{\second}\rlap{\textsuperscript{\dag}} & 3.0e+00
    & \qty{300}{\second}\rlap{\textsuperscript{\dag}} & 7.2e+00 \\
 & MS
    & \qty{3.3}{\second} & 3.0e-08
    & \qty{9.7}{\second} & 5.2e-08
    & \qty{26}{\second} & 2.2e-07 \\
\resultgroup{64}{4} & IBP
    & \qty{19}{\second} & 7.9e-03
    & \qty{17}{\second} & 1.0e-02
    & \qty{16}{\second} & 1.3e-02 \\
 & MAAIPM
    & \qty{115}{\second} & 8.1e-04
    & \qty{122}{\second} & 1.1e-03
    & \qty{144}{\second} & 1.7e-03 \\
 & PD
    & \qty{300}{\second}\rlap{\textsuperscript{\dag}} & 1.8e+00
    & \qty{300}{\second}\rlap{\textsuperscript{\dag}} & 4.4e+00
    & \qty{300}{\second}\rlap{\textsuperscript{\dag}} & 8.4e+00 \\
 & MS
    & \qty{25}{\second} & 2.5e-08
    & \qty{70}{\second} & 4.6e-08
    & \qty{243}{\second} & 7.5e-08 \\
\bottomrule
\end{tabular}
\endgroup

\end{table}

MS achieves mean relative errors below~$10^{-6}$ in every configuration, is faster than PD
throughout, and is faster than MAAIPM on every configuration except~$J = \tn = 64$.
IBP is faster on the larger configurations, with mean errors between approximately~$0.8\%$
and~$2.7\%$.
PD reaches the time limit in every configuration except~$J = 16$, $\tn \in \{ 16, 32 \}$.
At~$J = 16$, $\tn = 32$, one MAAIPM run suffered numerical instabilities and returned a barycenter
with~$14.6\%$ relative error, while the remaining nine runs averaged~$1.8 \times 10^{-3}$.

\subsection{Higher-dimensional instances}
We use the same random construction in~$[0, 1]^d$ for~$d = 3, \dots, 7$.
We test~$(J, \tn) = (16, 16)$, $(16, 32)$, and~$(32, 16)$, with ten instances per configuration
and a~$300$-second limit per run.
IBP and MAAIPM use~$n_{\mathrm{grid}} = 16$, giving~$16^d$ grid points, and IBP
uses $\varepsilon_{\mathrm{ent}} = 2^{-9}$.
Here, MS omits vertex enumeration from line~4 of~\cref{alg:practical_algo} and updates~$\pi$
by maximizing over~$\{ \pi, \, \lambda + \us \ones \}$ in line~7.
PD is omitted because its implementation is two-dimensional.
\Cref{tab:unif_rand_hd_table} uses the averaging conventions of~\cref{tab:unif_2d_table}.
If a method times out or fails on every instance at a given dimension for a fixed~$(J, \tn)$,
it is omitted in higher dimensions.

\begin{table}[htbp]
	\centering
	\caption{
		Mean runtime and relative error in higher dimensions.
		A dagger indicates that at least one run exceeded the~$300$-second time limit, and a dash
		indicates an unavailable value.
	}
	\label{tab:unif_rand_hd_table}
	\small
	\begingroup
\newcommand{\resultgroup}[2]{\midrule\multirow{#2}{*}{$d = #1$}}
\setlength{\tabcolsep}{5pt}
\sisetup{exponent-product=\times, table-align-exponent=true}
\begin{tabular}{cr *{3}{r S[table-format=1.1e-1, print-zero-exponent=true]}}
\toprule
 & & \multicolumn{2}{c}{$J = 16$, $\tn = 16$}
    & \multicolumn{2}{c}{$J = 16$, $\tn = 32$}
    & \multicolumn{2}{c}{$J = 32$, $\tn = 16$} \\
\cmidrule(lr){3-4} \cmidrule(lr){5-6} \cmidrule(lr){7-8}
 & Method
    & {Time} & {Rel. err.}
    & {Time} & {Rel. err.}
    & {Time} & {Rel. err.} \\
\resultgroup{3}{3} & IBP
    & \qty{2.5}{\second} & 3.1e-02
    & \qty{1.9}{\second} & 4.4e-02
    & \qty{4.6}{\second} & 2.4e-02 \\
 & MAAIPM
    & \qty{63}{\second} & 9.9e-03
    & \qty{67}{\second} & 1.4e-02
    & \qty{84}{\second} & 7.3e-03 \\
 & MS (ours)
    & \qty{0.95}{\second} & 1.5e-08
    & \qty{3.0}{\second} & 2.3e-08
    & \qty{8.0}{\second} & 1.4e-08 \\
\resultgroup{4}{3} & IBP
    & \qty{62}{\second} & 3.1e-02
    & \qty{56}{\second} & 4.2e-02
    & \qty{140}{\second} & 2.5e-02 \\
 & MAAIPM
    & {---} & {---}
    & {---} & {---}
    & {---} & {---} \\
 & MS
    & \qty{1.2}{\second} & 8.4e-09
    & \qty{3.9}{\second} & 1.2e-08
    & \qty{10}{\second} & 9.1e-09 \\
\resultgroup{5}{2} & IBP
    & \qty{300}{\second}\rlap{\textsuperscript{\dag}} & {---}
    & \qty{300}{\second}\rlap{\textsuperscript{\dag}} & {---}
    & \qty{300}{\second}\rlap{\textsuperscript{\dag}} & {---} \\
 & MS
    & \qty{1.7}{\second} & 5.9e-09
    & \qty{5.8}{\second} & 8.5e-09
    & \qty{14}{\second} & 6.2e-09 \\
\resultgroup{6}{1} & MS
    & \qty{3.0}{\second} & 4.3e-09
    & \qty{10}{\second} & 1.7e-08
    & \qty{23}{\second} & 5.0e-09 \\
\resultgroup{7}{1} & MS
    & \qty{6.8}{\second} & 4.2e-09
    & \qty{26}{\second} & 5.1e-09
    & \qty{46}{\second} & 3.8e-09 \\
\bottomrule
\end{tabular}
\endgroup

\end{table}

MAAIPM runs out of memory on all instances at~$d = 4$, and IBP exceeds the time limit on all
instances at~$d = 5$, both due to the~$16^d$ growth of the grid.
MS returns a barycenter in every run, with mean runtimes of~$0.95$--$46$ seconds and mean relative
errors at most~$2.3 \times 10^{-8}$. 
To the authors' best knowledge, no other existing implementations can handle the setting of moderate
dimension and high precision.

\section{Conclusions}
\label{sec:conc_disc}

We proposed an iterative geometric algorithm for computing discrete~$2$-Wasserstein barycenters
using fixed-support subproblems on candidate sets built from the projected lower-hull vertices of a
lifted Minkowski sum.
This construction yields a globally feasible dual midpoint update that halves the duality gap in
each iteration, extends to controlled inexact subproblem solves, and gives an exact polynomial-time
algorithm for rational input in fixed dimension.

Across the numerical experiments, our implementation computes highly accurate barycenters for
all tested configurations, and runs faster than the unregularized baselines on nearly all of them.
Entropic regularization can be faster on larger two-dimensional instances at the cost of
substantially larger error, while grid-based methods become impractical as the dimension increases.
The numerical experiments show that our method can compute high-precision~$2$-Wasserstein 
barycenters even in moderate dimension (here~$d = 5$ to~$7$).
To the best of our knowledge, no other existing implementations can handle this setting.

Natural theoretical directions for future work include complexity bounds for the inner solver,
convergence guarantees for larger dual steps and more selective support updates, and extensions to
general~$p$-Wasserstein barycenters.
On the practical side, systematic tuning or adaptive selection of the algorithm's parameters and
parallel or high-performance implementations are also promising directions.

\bibliography{refs}

\end{document}